\documentclass[11pt]{amsart}

\usepackage[T1]{fontenc}
\usepackage{lmodern}
\usepackage{amsmath,amssymb,mathrsfs}
\usepackage{microtype}
\usepackage[margin=1in]{geometry}

\usepackage{tikz,tikz-cd,pgfplots}
\pgfplotsset{compat=1.18}
\usepackage{caption,placeins}
\usetikzlibrary{arrows.meta,positioning}
\definecolor{ink}{HTML}{26343D}
\definecolor{mapblue}{HTML}{315F78}
\definecolor{exception}{HTML}{9A5B3F}
\definecolor{pale}{HTML}{EEF2F4}
\tikzset{
  >=Latex,
  every picture/.style={line cap=round,line join=round},
  morphism/.style={-{Latex[length=2mm]},line width=.65pt,draw=ink},
  guide/.style={draw=black!28,line width=.35pt},
  exceptional/.style={draw=exception,line width=1pt},
  basecurve/.style={draw=mapblue,line width=1pt},
  point/.style={circle,fill=ink,inner sep=1.4pt},
  paneltitle/.style={font=\small\scshape,text=ink},
  note/.style={font=\footnotesize,align=center,text=ink}
}
\usepackage[hidelinks]{hyperref}

\newtheorem{theorem}{Theorem}[section]
\newtheorem{lemma}[theorem]{Lemma}
\newtheorem{corollary}[theorem]{Corollary}
\theoremstyle{remark}
\newtheorem{remark}[theorem]{Remark}

\newcommand{\OO}{\mathcal O}
\newcommand{\PP}{\mathcal P}
\newcommand{\FF}{\mathscr F}
\newcommand{\CC}{\mathbb C}
\newcommand{\ZZ}{\mathbb Z}
\newcommand{\QQ}{\mathbb Q}
\newcommand{\JJ}{\mathcal J}
\newcommand{\NN}{\mathcal N}
\newcommand{\MM}{\mathcal M}
\newcommand{\LL}{\mathcal L}
\newcommand{\tP}{\widetilde{\mathcal P}}
\newcommand{\fraka}{\mathfrak a}
\newcommand{\KK}{\mathscr K}
\DeclareMathOperator{\Tot}{Tot}
\DeclareMathOperator{\divisor}{div}
\DeclareMathOperator{\Spec}{Spec}
\DeclareMathOperator{\rk}{rk}
\DeclareMathOperator{\id}{id}
\numberwithin{equation}{section}

\title[Weil divisors and jumping numbers]{Weil divisors and accumulating jumping numbers}
\author{Christopher Hacon}
\address{Department of Mathematics\\
University of Utah\\
155 S 1400 E\\
Salt Lake City, Utah 84112}
\email{hacon@math.utah.edu}
\thanks{Christopher Hacon was partially supported by the NSF research
 grants DMS-1952522, DMS-1840190, and DMS-2301374}
\author{Stefano Urbinati}
\address{Universit\`a degli Studi di Udine, Dipartimento di Scienze
Matematiche, Informatiche e Fisiche, Via delle Scienze, 206 -- 33100
Udine, Italy}
\email{stefano.urbinati@uniud.it}
\thanks{Stefano Urbinati was partially supported by the project DM737 ``Birational geometry,
Fano manifolds and torus actions'', CUP G25F21003390007, European Union
funds, NextGenerationEU}
\date{}
\hypersetup{
  pdftitle={Weil divisors and accumulating jumping numbers},
  pdfauthor={Christopher Hacon and Stefano Urbinati},
  pdfsubject={Uniform global generation, almost ampleness, and accumulating jumping numbers}
}

\begin{document}

\begin{abstract}
In this paper we construct two examples of pathological behaviour of non $\QQ$-Cartier Weil divisors. In the first example, we construct  a Gorenstein log canonical threefold $X$ and a numerically Cartier, Weil divisor $D$ such that there does not exist an ample Cartier divisor $A$ for which $\OO _X(m(D+A))$ is generated for all integers $m>0$.
This answers negatively a conjecture of Urbinati. On the positive side, we show that, the obstruction to uniform generation is supported on uniformly controlled thickenings
of the singular locus. 
In the second example, we construct a normal projective fourfold and a coherent ideal whose de Fernex--Hacon jumping numbers include $1-1/(9n)$ for every positive integer $n$, and
therefore accumulate at $1$. 
Both constructions use the Poincar\'e bundle
on a product of elliptic curves.
\end{abstract}

\maketitle

\section{Introduction}

Let $X$ be a normal complex projective variety and let $D$ be a Weil divisor on $X$. By Serre's theorem, we know that each sheaf $\OO_X(mD)$ becomes globally generated after tensoring with a sufficiently ample line bundle. 
It is natural to ask whether the required twists can be chosen to grow linearly with $m$. 
For a Cartier divisor $D$, we can always choose an ample Cartier divisor $A$ such that $\OO_X(D+A)$ is globally generated and then we simply observe that the multiplication maps $\OO _X(D)^{\otimes m}\to \OO_X(mD)$ are surjective, and so the tensor powers $\OO _X(D+A)^{\otimes m}=\OO_X(m(D+A))$ are also globally generated. 
For a general Weil divisor, 
$\OO_X(mD)$ and  $\OO_X(D)^{\otimes m}$ do not agree and so this argument does not apply.

In \cite[Proposition~5.5]{Urb12}, Urbinati proves that, if $X$ has isolated singularities or is of klt type, then there exists a very ample Cartier divisor $A$ such that
\[ \OO_X(mD)\otimes\OO_X(A)^{\otimes m} \]
is globally generated for every $m\geq1$. He conjectures that the same conclusion should hold for arbitrary normal projective varieties 
(see \cite[Remark~5.6]{Urb12}). 
We will show that this conjecture fails already for a Gorenstein log canonical threefold. In particular the results of \cite{Urb12} are optimal.

\begin{theorem}\label{thm:generation}
There exists a normal projective Gorenstein log canonical threefold $X$, with singular locus consisting of a smooth elliptic curve $\Sigma$, and a numerically Cartier, integral Weil divisor $D$ on $X$ such that, for every integer $m\geq1$ and every Cartier divisor $B$ on $X$, global generation of $\OO_X(mD+B)$ implies
\begin{equation}\label{eq:mainbound} 3\deg\bigl(\OO_X(B)|_\Sigma\bigr)\geq m^2. \end{equation}
In particular, for every ample Cartier divisor $A$, the sheaf $\OO_X(m(D+A))$ fails to be globally generated for every sufficiently large $m$. 
\end{theorem}

The idea is to detect the obstruction on the singular curve. We
construct vector bundle quotients
\[ \OO_X(mD)|_\Sigma\twoheadrightarrow V_m, \qquad \rk V_m=3,\qquad \deg V_m=-m^2. \]
Note that if $\OO_X(mD+B)$ is globally generated, then so is
$V_m\otimes\OO_X(B)|_\Sigma$, and in particular its determinant must have nonnegative degree. 
This implies \eqref{eq:mainbound}. If $A$ is an ample divisor and $B=mA$, then tensoring by  $\OO _X(B)$ contributes linearly in $m$ to the degree on $\Sigma$, and hence it cannot compensate for the quadratic term.

In Section~\ref{sec:almost-ample}, we deduce that no
$\mathbb Q$-Cartier twist of $D$ is nef or almost ample in the sense
of Chiecchio--Urbinati \cite{CU15}.

In Section~\ref{sec:singular-support}, we show that the failure of uniform global generation can nevertheless be controlled in a uniform linear way.  We prove that for any Weil divisor $D$ the sheaves $\OO_X(mD)$ have subsheaves with regularity bounded linearly in $m$, and quotients annihilated by linearly growing powers of the ideal of the singular locus $\operatorname{Sing}(X)$. 
Thus the obstruction to uniform generation is concentrated in a controlled thickening of the singular locus.

Uniform generation is used in \cite[Theorem~5.2]{Urb12} to prove discreteness of jumping numbers under appropriate hypotheses. 
Since the threefold in Theorem~\ref{thm:generation} is Gorenstein, for each fixed ideal its multiplier ideals are computed on a fixed log resolution and have discrete jumping numbers, so a different approach is required. 
Our second construction gives the following result.

\begin{theorem}\label{thm:accumulation}
There exist a normal projective fourfold $\overline Z$, a nonzero coherent ideal $\overline\fraka\subset\OO_{\overline Z}$, and a closed point $x\in\overline Z$ such that every number
\[  t_n=1-\frac{1}{9n},\qquad n\geq1, \]
is a jumping number at $x$ of the de Fernex--Hacon multiplier ideals $\JJ(\overline Z,\overline\fraka^t)$. In particular, these jumping numbers accumulate at $1$.
\end{theorem}

Thus the singularity hypotheses in \cite[Theorem~5.2]{Urb12} cannot be omitted. We recall that discreteness is also known when the non-$\QQ$-Cartier locus of the canonical divisor is zero-dimensional \cite[Theorem~1.4]{Gra16}, and when the anticanonical algebra is finitely generated outside of a finite set \cite[Theorem~B]{GS18}. 
For numerically $\QQ$-Gorenstein varieties, a fixed-resolution formula is available \cite{BdFFU15}.
The fourfold that we construct has nonisolated singularities and is not numerically $\QQ$-Gorenstein at $x$.
The two examples in this paper arise from the same numerical computations on $E\times E$.

\section{Failure of uniform global generation}\label{sec:construction}

\subsection{The threefold $X$ and the divisor $D$}

We work over the complex numbers $\CC$. Fix an elliptic curve $(E,o)$ and put $\LL=\OO_E(3o)$, a line bundle that embeds $E$ as a smooth plane cubic.
On $S=E\times E$, we let $p_1,p_2$ be the projections and $\LL_i=p_i^*\LL$. 
We denote $L_i=c_1(\LL_i)$ for the corresponding numerical classes. 
Let $C\subset\mathbf P^3$ be the projective cone over $(E,\LL)$, with vertex $v$, and 
\[ X=C\times E,\qquad \Sigma=\{v\}\times E. \]
Projection away from the vertex defines the morphism $\rho:C\setminus\{v\}\to E$.
The surface $C$ is a hypersurface with a unique singular point $v$, and it is therefore Gorenstein, Cohen--Macaulay and regular in codimension one, hence normal by Serre's criterion. 
It follows that $X$ is normal, projective and Gorenstein, with singular locus $\Sigma$.

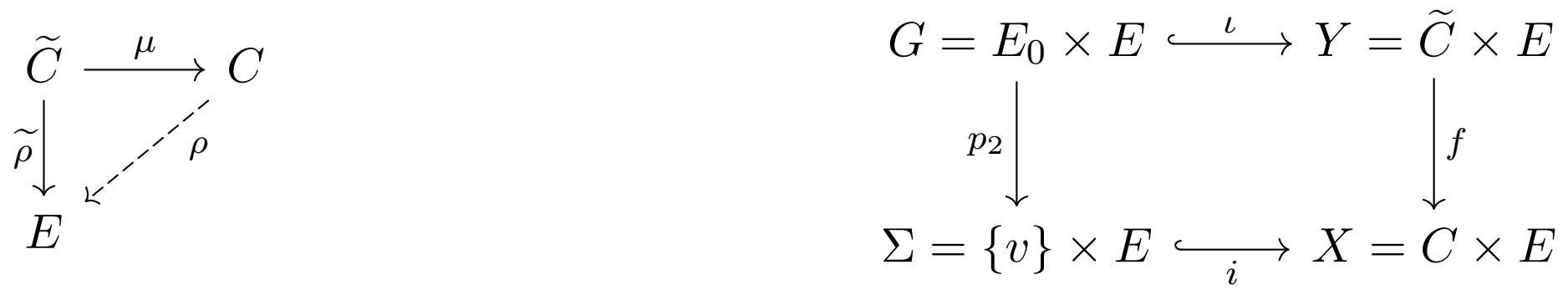
\begin{figure}[!htbp]
\centering
\begin{minipage}[t]{.45\linewidth}
\centering
\begin{tikzcd}[row sep=2.0em,column sep=2.5em]
\widetilde C \arrow[r,"\mu"] \arrow[d,"\widetilde\rho"']
  & C \arrow[dl,dashed,"\rho",near start] \\
E &
\end{tikzcd}
\end{minipage}\hfill
\begin{minipage}[t]{.52\linewidth}
\centering
\begin{tikzcd}[row sep=2.6em,column sep=2.4em]
G=E_0\times E \arrow[r,hook,"\iota"] \arrow[d,"p_2"']
  & Y=\widetilde C\times E \arrow[d,"f"] \\
\Sigma=\{v\}\times E \arrow[r,hook,"i"'] & X=C\times E
\end{tikzcd}
\end{minipage}
\caption{The ruling on the blow-up resolves the rational projection from the vertex. Under $G\simeq E\times E$ and $\Sigma\simeq E$, the restriction of $f$ to the exceptional divisor is the second projection.}
\label{fig:resolution}
\end{figure}

Let \(\mu:\widetilde C\longrightarrow C \) be the resolution given by blowing-up the vertex. 
The surface $\widetilde C$ is a smooth ruled surface over $E$, with ruling $\widetilde\rho:\widetilde C\to E$. 
Its exceptional curve $E_0$ is a section of the ruling and it satisfies
\[ E_0\simeq E,\qquad \OO_{E_0}(E_0)\simeq \LL^{-1},\qquad E_0^2=-3. \]
A standard computation gives $K_{\widetilde C}+E_0=\mu^*K_C$. In particular $C$ is log canonical but not klt.
Set
\[ Y=\widetilde C\times E,\qquad f=\mu\times\id_E:Y\longrightarrow X,\qquad G=E_0\times E. \]
One sees that $\OO_Y(-G)$ is $f$-ample and \(K_Y+G=f^*K_X,\) so that $X$ is also log canonical but not klt.
Figure~\ref{fig:resolution} records the given resolution and its restriction to the exceptional divisor.

We will now construct the divisor $D$. Write
\[ U=(C\setminus\{v\})\times E,\qquad j:U\hookrightarrow X,\qquad r=\rho\times\id_E:U\longrightarrow E\times E. \]
Let $\Delta\subset S$ be the diagonal. Consider the normalized Poincar\'e bundle
\[ \PP=\OO_{E\times E} \bigl(\Delta-\{o\}\times E-E\times\{o\}\bigr). \]
For $t\in E$, its restriction to the first factor is
\begin{equation}\label{eq:poincare-fiber} \PP_t:=\PP|_{E\times\{t\}}\simeq\OO_E(t-o). \end{equation}
Thus the second factor parametrizes degree-zero line bundles on the first factor. 
Pulling this family back via $r$ gives a line bundle on $U$, which corresponds to a Weil divisor on $X$.
We write $F_1=\{o\}\times E$, $F_2=E\times\{o\}$, and $P=\Delta-F_1-F_2$, so that $\PP=\OO_{E\times E}(P)$.
The divisor $D$ is  obtained by pulling back the terms of $P$ to $U$ and taking
their closures in $X$.
Let $T$ be the closure of the graph of $\rho$
\[ T=\overline{\{(x,\rho(x)):x\in C\setminus\{v\}\}}\ {\subset X}. \]
Since $r(x,t)=(\rho(x),t)$, we have $T\cap U=r^{-1}(\Delta)$.
The graph is isomorphic to $C\setminus\{v\}$, so $T$ is a prime Weil divisor on $X$.

Let $\ell_o$ be the line joining $v$ to $o$ so that  $\ell_o=\overline{\rho^{-1}(o)}{\subset C}$, and
\[ \overline{r^{-1}(\{o\}\times E)}=\ell_o\times E\ {\subset X}, \qquad \overline{r^{-1}(E\times\{o\})}=C\times\{o\}\subset X. \]
We therefore define
\begin{equation}\label{eq:divisor} D=T-(\ell_o\times E)-(C\times\{o\}). \end{equation}
By construction, \(\OO_U(D|_U)\simeq r^*\PP. \)

Since $X$ is normal and $X\setminus U=\Sigma$ has codimension two, a rank-one reflexive sheaf on $X$ is determined by its restriction to $U$. 
Hence, for every $m\geq1$, we have
\begin{equation}\label{eq:extension} \FF_m:=\OO_X(mD)=j_*r^*\PP^{\otimes m}. \end{equation}

\FloatBarrier
\subsection{Quotient along the singular curve}

The ruling on $\widetilde C$ defines a morphism
\[ q=\widetilde\rho\times\id_E:Y\longrightarrow E\times E. \]
Let $i:\Sigma\hookrightarrow X$ and $\iota:G\hookrightarrow Y$ be the inclusions. 
Identifying $G$ with $E\times E$, we have
\begin{equation}\label{eq:exceptional-geometry} q|_G=\id_{E\times E},\qquad f\circ\iota=i\circ p_2,\qquad \OO_G(-G)\simeq p_1^*\LL. \end{equation}
For $m\geq1$, set $\tP_m=q^*\PP^{\otimes m}$. This line bundle restricts to $r^*\PP^{\otimes m}$ over $f^{-1}(U)\simeq U$.

\begin{figure}[!htbp]
\centering
\begin{tikzcd}[column sep=4.8em,row sep=2.4em] U \arrow[r,hook,"\widetilde j"] \arrow[d,"r"']   \arrow[rr,bend left=22,"j"]  & Y \arrow[r,"f"] \arrow[d,"q"] & X \\ E\times E \arrow[r,equal] & E\times E & \end{tikzcd}
\caption{The pullback $r^*\PP$ extends to $q^*\PP$ on $Y$. Here $\widetilde j$ identifies $U$ with $Y\setminus G$, so $f\circ\widetilde j=j$ and $q\circ\widetilde j=r$. On $G\simeq E\times E$, one has $q|_G=\id$ and $f|_G=i\circ p_2$.}
\label{fig:maps}
\end{figure}
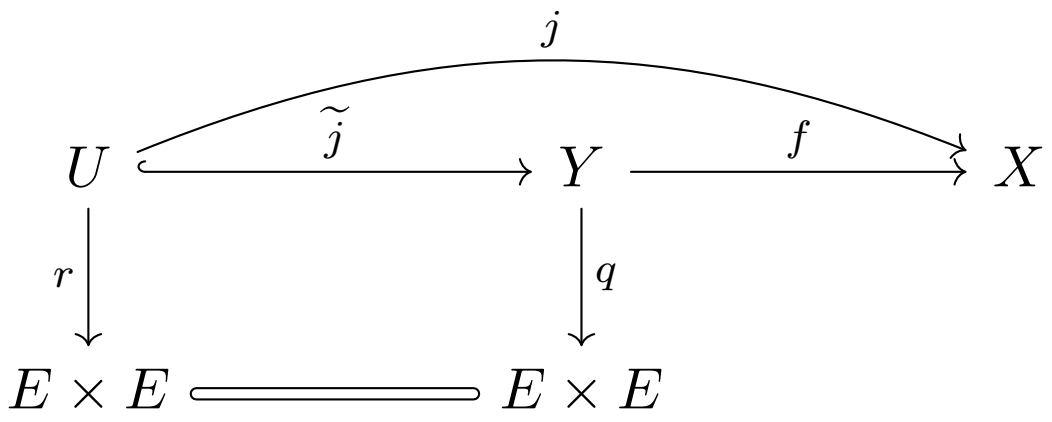

The restriction of $\tP_m(-G)$ to $G$ describes the term of order one in the filtration induced by vanishing along $G$. By
\eqref{eq:exceptional-geometry}, it is
\[ \tP_m(-G)|_G\simeq \mathcal N_m:=p_1^*\LL\otimes\PP^{\otimes m}. \]
Since $f$ contracts the fibers of $p_2$ on $G$, we consider the direct
image
\(V_m=p_{2*}\mathcal N_m. \)
The following lemma shows that $V_m$ is a  quotient of the restriction of $\FF_m$ to $\Sigma$.

\begin{lemma}\label{lem:quotient}
For every integer $m\geq1$, there is a surjective homomorphism of coherent sheaves
\[ \FF_m|_\Sigma\longrightarrow V_m,
\qquad \FF_m|_\Sigma:=\FF_m\otimes_{\OO_X}\OO_\Sigma. \]
\end{lemma}

\begin{proof}
Fix an integer $m\geq1$. 
Since $f$ is an isomorphism on the complement of $G$, a local section of $\FF_m$ pulls back to a rational section of $\tP_m$ that is regular away from $G$, and its only possible poles lie along $G$. 
 Conversely, a section of any $\tP_m(kG)$ restricts to a section of $r^*\PP^{\otimes m}$ on $U$. 
 Thus, as subsheaves of $j_*r^*\PP^{\otimes m}$,
\begin{equation}\label{eq:allowing-poles} \FF_m=\bigcup_{k\geq0}f_*\tP_m(kG). \end{equation}

We compare these direct images using the restriction sequences
\[ 0\longrightarrow\tP_m((k-1)G) \longrightarrow\tP_m(kG) \longrightarrow \iota_*\bigl(\PP^{\otimes m}\otimes p_1^*\LL^{-k}\bigr) \longrightarrow0, \qquad k\geq0. \]
For $k>0$, the line bundle in the last term has degree $-3k$ on every fiber of $p_2$, so its direct image under $p_2$ vanishes. For $k=0$,
\eqref{eq:poincare-fiber} gives \( \PP^{\otimes m}|_{E\times\{t\}} \simeq\OO_E\bigl(m(t-o)\bigr). \)
This degree-zero line bundle is nontrivial unless $t$ belongs to the finite subgroup $E[m]$ of $m$-torsion points. 
If $W\subset E$ is a nonempty open subset, then any section of $\PP^{\otimes m}$ over $E\times W$ vanishes on the dense open subset $E\times(W\setminus E[m])$, and hence is zero. It follows that
\(p_{2*}\PP^{\otimes m}=0. \)
In particular, a nonzero section on a fiber over $E[m]$ does not extend to a section over any neighborhood of the corresponding base point.
We then have the following vanishing  \(f_*\iota_*(\mathcal P^{\otimes m}\otimes p_1^*L^{-k})=i_*p_{2*}
(\mathcal P^{\otimes m}\otimes p_1^*L^{-k})=0\) for $k\geq 0$. Pushing forward the above short exact sequences gives
\[ f_*\tP_m(-G)=f_*\tP_m =f_*\tP_m(G)=f_*\tP_m(2G)=\cdots. \]
Together with \eqref{eq:allowing-poles}, this proves
\begin{equation}\label{eq:exceptional-pushforward} \FF_m=f_*\tP_m(-G). \end{equation}
Thus allowing poles along $G$ produces no additional sections and in fact, all sections of $\OO _X(mD)$ vanish along $G$.

To obtain the surjection  $\mathcal F _m|_\Sigma \to V_m$, we will need the following higher direct image vanishing. We claim that
\begin{equation}\label{eq:exceptional-vanishing} R^1f_*\tP_m(-kG)=0\qquad(k\geq1).\end{equation}
Since $\OO_Y(-G)$ is $f$-ample, relative Serre vanishing proves this for $k\gg0$. 
To descend to $k=1$, consider, for each $k\geq1$, the short exact sequence
\begin{equation}\label{eq:exceptional-restriction} 0\longrightarrow\tP_m(-(k+1)G) \longrightarrow\tP_m(-kG) \longrightarrow \iota_*\bigl(\PP^{\otimes m}\otimes p_1^*\LL^k\bigr) \longrightarrow0. \end{equation}
On a fiber $E\times\{t\}$, the line bundle in the last term restricts to $\LL^k\otimes\PP_t^{\otimes m}$, which has degree $3k>0$.
Since $K_E\simeq0$, then \(H^1\bigl(E,\LL^k\otimes\PP_t^{\otimes m}\bigr)=0\) for every\(t\in E.\)
By Cohomology and base change we have
\[ R^1f_*\iota_*\bigl(\PP^{\otimes m}\otimes p_1^*\LL^k\bigr) =i_*R^1p_{2*}\bigl(\PP^{\otimes m}\otimes p_1^*\LL^k\bigr)=0. \]
Pushing forward the short exact sequence \eqref{eq:exceptional-restriction} shows that if $R^1f_*\tP_m(-(k+1)G)=0$ then $R^1f_*\tP_m(-(k)G)=0$. 
Descending induction then proves \eqref{eq:exceptional-vanishing}.

Finally, pushing forward \eqref{eq:exceptional-restriction} with $k=1$,
using \eqref{eq:exceptional-pushforward} and the vanishing for $k=2$, we obtain a short exact sequence
\[ 0\longrightarrow f_*\tP_m(-2G) \longrightarrow\FF_m\longrightarrow i_*V_m\longrightarrow0.\]
The ideal sheaf $\mathcal I_\Sigma$ annihilates $i_*V_m$, and so this surjection factors through
\(\FF_m/\mathcal I_\Sigma\FF_m \simeq i_*\bigl(\FF_m\otimes_{\OO_X}\OO_\Sigma\bigr). \)
We therefore have the required surjection $\FF_m|_\Sigma\twoheadrightarrow V_m$.
\end{proof}

\FloatBarrier
\subsection{Numerical obstruction}

We compute the rank and degree of the quotient. The rank depends only on the degree of $\LL$ on the fibers of $p_2$. The degree however also depends on the multiple of the Poincar\'e bundle.

\begin{lemma}\label{lem:degree} For every $m\geq1$, the sheaf $V_m$ is a vector bundle of rank three and degree $-m^2$. \end{lemma}

\begin{proof}
Recall that $\mathcal N_m=p_1^*\LL\otimes\PP^{\otimes m}$ and $V_m=p_{2*}\mathcal N_m$. 
On each fiber of $p_2$, the restriction of $\mathcal N_m$ is $\LL\otimes\PP_t^{\otimes m}$, of degree three.
By Serre duality and Riemann--Roch on $E$ we have
\[h^1\bigl(E,\LL\otimes\PP_t^{\otimes m}\bigr)=0,\qquad h^0\bigl(E,\LL\otimes\PP_t^{\otimes m}\bigr)=3\]
for every $t\in E$. Hence, cohomology and base change gives $R^1p_{2*}\mathcal N_m=0$ and shows that $V_m$ is locally free of rank three.
To compute the degree of $V_m$, we write on $E\times E$
\[ F_1=\{o\}\times E,\qquad F_2=E\times\{o\},\qquad P=\Delta-F_1-F_2, \]
and so $\PP=\OO_{E\times E}(P)$. The curves $\Delta,F_1,F_2$ have self-intersection zero, and any two distinct curves among them intersect transversely at $(o,o)$. Consequently
\[ \Delta^2=F_1^2=F_2^2=0,\qquad \Delta\cdot F_1=\Delta\cdot F_2=F_1\cdot F_2=1, \]
and therefore \(P^2=(\Delta-F_1-F_2)^2=-2. \)
Since $L_1\equiv 3F_1$ and $L_2\equiv 3F_2$, then
\begin{equation}\label{eq:intersections}  L_1^2=L_2^2=L_1\cdot P=L_2\cdot P=0,\qquad  L_1\cdot L_2=9,\qquad P^2=-2. \end{equation}
Since $K_{E\times E}=0$ and $\chi(\OO_{E\times E})=0$, Riemann--Roch on $E\times E$ gives
\[\chi(E\times E,\mathcal N_m)  =\frac12(L_1+mP)^2=\frac12\bigl(L_1^2+2mL_1\cdot P+m^2P^2\bigr)=-m^2.\] 
Finally, the vanishing of $R^1p_{2*}\mathcal N_m$ and the Leray spectral sequence identify this Euler characteristic with $\chi(E,V_m)$. Since $E$ has genus one, Riemann--Roch on $E$ yields
\[ \deg V_m=\chi(E,V_m)=\chi(E\times E,\mathcal N_m)=-m^2. \qedhere \]
\end{proof}

The two lemmas also show that $\FF_m$ is not invertible at any point
of $\Sigma$ since its fiber at these points surjects onto the
three-dimensional fiber of $V_m$. Note that $\FF_m$ is invertible on $U=X\setminus \Sigma$.

\begin{proof}[Proof of Theorem~\ref{thm:generation}]
Take $X$, $\Sigma$ and $D$ as constructed above. Fix $m\geq1$, let $B$
be a Cartier divisor on $X$, and suppose that $\OO_X(mD+B)$ is globally generated.
Since $B$ is Cartier,
\[ \OO_X(mD+B)\simeq\FF_m\otimes\OO_X(B). \]
Restricting to $\Sigma$ and tensoring the surjection in
Lemma~\ref{lem:quotient} by $\OO_X(B)|_\Sigma$ gives a quotient
\[ \OO_X(mD+B)|_\Sigma\twoheadrightarrow W_m:=V_m\otimes\OO_X(B)|_\Sigma. \]
Thus $W_m$ is globally generated, and in particular its determinant has nonnegative degree. By Lemma~\ref{lem:degree},
\[0\leq\deg\det W_m =\deg V_m+\rk(V_m)\deg\bigl(\OO_X(B)|_\Sigma\bigr) =-m^2+3\deg\bigl(\OO_X(B)|_\Sigma\bigr). \]
This proves \eqref{eq:mainbound}.

For an ample Cartier divisor $A$, put $a=\deg(\OO_X(A)|_\Sigma)>0$. Taking $B=mA$ in
\eqref{eq:mainbound} shows that global generation of $\OO_X(m(D+A))$ would imply $m^2\leq3ma$, and so $m\leq3a$.
This sheaf is therefore not globally generated for any $m>3a$.
\end{proof}

\FloatBarrier

\begin{remark}\label{rem:numerically-cartier}
The divisor $D$ is numerically Cartier. On the resolution $f:Y\to X$,
consider the Cartier divisor
\[ D'=q^*\bigl(\Delta-\{o\}\times E-E\times\{o\}\bigr). \]
Its three terms push forward to $T$, $\ell_o\times E$, and $C\times\{o\}$, respectively. 
Hence $f_*D'=D$, and $\OO_Y(D')\simeq q^*\PP$. Every integral curve contracted by $f$ is of the form $\Gamma_t=E_0\times\{t\}$ for some $t\in E$, and
\[ D'\cdot\Gamma_t =\deg\bigl(q^*\PP|_{\Gamma_t}\bigr) =\deg\PP_t=0. \]
Thus $D'$ is $f$-numerically trivial, proving the assertion.
In particular, the conjecture fails even for numerically Cartier Weil divisors. 
\end{remark}

\FloatBarrier

\section{Failure of almost ampleness}\label{sec:almost-ample}

We use the terminology of Chiecchio--Urbinati \cite[Definitions~2.3, 2.4 and~2.14]{CU15} in the absolute setting.
We will write $1\Vert m$ for $m$ a sufficiently divisible integer. 
 A Weil $\QQ$-divisor $M$ is \emph{asymptotically globally generated}, or \emph{agg}, if $\OO_X(mM)$ is globally generated for $1\Vert m$.
It is \emph{nef} if $M+A$ is agg for every ample $\QQ$-Cartier divisor $A$. It is \emph{almost ample} if, for every such $A$, there is a $b>0$ such that $bM-A$ is nef.
Every almost ample divisor is nef and agg \cite[Lemma~2.18(e)--(f)]{CU15}.

\begin{corollary}\label{cor:almost-ample}
Let $X$ and $D$ be as constructed in Section~\ref{sec:construction}.
For every $\QQ$-Cartier divisor $B$ on $X$, the divisor $D+B$ is neither agg nor nef. In particular, it is not almost ample.
For any ample Cartier divisor $H$, the divisors $D+nH$ are big and numerically Cartier for all sufficiently large integers $n$, but are not almost ample for any integer $n\geq0$.
\end{corollary}

\begin{proof}
Choose a positive integer $r$ such that $rB$ is a Cartier divisor, and set
\[ \beta=\frac1r\deg\bigl(\OO_X(rB)|_\Sigma\bigr). \]
For every positive integer $m$ divisible by $r$, the divisor $mB$ is Cartier. 
By Theorem~\ref{thm:generation}, global generation of $\OO_X(m(D+B))$ would imply
\[m^2\leq3\deg\bigl(\OO_X(mB)|_\Sigma\bigr)=3m\beta,\qquad\text{hence}\qquad m\leq3\beta.\]
Thus global generation fails for every multiple $m$ of $r$ with $m>3\beta$ and so $D+B$ is not agg.

Fix an ample Cartier divisor $A$. Arguing as above, it follows that $D+B+A$ is not agg, and so $D+B$ is not nef. 
The almost ampleness claim follows from \cite[Lemma~2.18(e)]{CU15}.

Finally, fix an ample Cartier divisor $H$. By Serre's theorem, there is an integer $n_0\geq0$ such that $H^0(X,\OO_X(D+n_0H))\ne0$. 
Hence $D+n_0H\sim F$ for an effective Weil divisor $F$, and for every integer $n>n_0$,
we have \(D+nH\sim F+(n-n_0)H. \)
This is a sum of an effective Weil divisor and an ample Cartier divisor, so $D+nH$ is big by \cite[Definition~2.16]{CU15}.
It is numerically Cartier by Remark~\ref{rem:numerically-cartier}. 
Its failure to be almost ample follows from the first assertion with $B=nH$.
\end{proof}

\section{Uniform generation away from the singular locus}\label{sec:singular-support}

The preceding counterexample shows that the singular locus can prevent uniform global generation of divisorial sheaves. 
The following theorem shows that the failure of uniform global generation is uniformly controlled by thickenings of the singular locus. This result complements \cite[Proposition~5.5]{Urb12}.

For an ample Cartier divisor $H$, we write $\operatorname{reg}_H\mathcal E\leq r$ if $H^i(X,\mathcal E((r-i)H))=0$ for all $i>0$.
When $H$ is very ample, this is the usual Castelnuovo--Mumford regularity.

\begin{theorem}\label{thm:singular-support}
Let $X$ be a normal complex projective variety, let $\Sigma=\operatorname{Sing}(X)$ with its reduced structure, and let $D$ be a Weil divisor. 
Fix an ample Cartier divisor $H$ on $X$.
There are positive integers $a,b$, and coherent sheaves $\mathcal G_m,\mathcal Q_m$ ($m\geq 1$) fitting into a short exact sequence
\begin{equation}\label{eq:singular-sequence} 0\longrightarrow\mathcal G_m \longrightarrow\OO_X(mD) \longrightarrow\mathcal Q_m\longrightarrow0\end{equation}
such that
\begin{equation}\label{eq:singular-estimates}\operatorname{reg}_H\mathcal G_m\leq am,\qquad\mathcal I_{\Sigma}^{bm}\mathcal Q_m=0.\end{equation}
Moreover, for every $m\geq1$ and every integer $k\geq am$, we have that 
\begin{equation}\label{eq:singular-equivalence} \OO_X(mD+kH)\text{ is globally generated} \qquad{\rm iff}\qquad \mathcal Q_m(kH)\text{ is globally generated}. \end{equation}
\end{theorem}

\begin{proof}
Put $d=\dim X$ and fix a canonical divisor $K_X$.
By Serre's theorem, we can choose positive integers $u,v$ such that $\OO_X(D+uH)$ and $\OO_X(vH-K_X)$ are globally generated.
Choose a resolution $f:Y\to X$ which is an isomorphism over $X_{\mathrm{reg}}$ and on which the images of both divisorial sheaves become invertible. We also choose $K_Y$ so that $f_*K_Y=K_X$.
Write
\[ \OO_X(D)\cdot\OO_Y=\OO_Y(B),\qquad \OO_X(vH-K_X)\cdot\OO_Y=\OO_Y(C). \]
Here the products denote images inside the constant sheaf of rational functions on $Y$. 
One sees that the line bundles \(\OO_Y(B+uf^*H),\) \(\OO_Y(C)\) are globally generated and therefore nef. Set
\[ M_m=K_Y+C+mB-vf^*H,\qquad \mathcal G_m=f_*\OO_Y(M_m),\qquad \mathcal Q_m=\OO_X(mD)/\mathcal G_m. \]
Over $X_{\mathrm{reg}}$, the divisor $M_m$ agrees with $mD$, and since $X$ is normal, we have a natural inclusion $\mathcal G_m\hookrightarrow\OO_X(mD)$, which is an equality on $X_{\mathrm{reg}}$. 
In particular, $\mathcal Q_m$ is supported on $\Sigma$, and \eqref{eq:singular-sequence} is exact.

We will first establish the assertions concerning regularity and global generation. The divisor
\[ M_m-K_Y=C+mB-vf^*H \equiv_X C+m(B+uf^*H)\]
is nef and big over $X$, because $B+uf^*H$ and $C$ are nef, and relative bigness holds for a birational morphism. Relative Kawamata--Viehweg vanishing then yields
\begin{equation}\label{eq:singular-relative-vanishing} R^jf_*\OO_Y(M_m)=0\qquad (j>0). \end{equation}
By the projection formula, a similar vanishing holds for $M_m+kf^*H$, for every integer $k$.

Choose a positive integer $q$ such that $qH$ is very ample, and choose an integer $a>u+v+dq$.
For $m\geq1$, $k\geq am$ and $1\leq i\leq d$ we can write
\[M_m+(k-iq)f^*H =K_Y+C+m(B+uf^*H) +(k-iq-v-um)f^*H. \]
The last coefficient is positive, since
\(k-iq-v-um\geq(a-u)m-v-dq>0. \)
The divisor $M_m+(k-iq)f^*H -K_Y$  is nef and big since both $C$ and $B+uf^*H$ are nef, whilst $f^*H$ is nef and big.
Absolute Kawamata--Viehweg vanishing, together with \eqref{eq:singular-relative-vanishing}, gives
\begin{equation}\label{eq:singular-regularity-vanishing} H^i\bigl(X,\mathcal G_m((k-iq)H)\bigr)=0 \qquad(1\leq i\leq d). \end{equation}
Thus $\mathcal G_m(kH)$ is $0$-regular with respect to the very ample divisor $qH$, and is globally generated. Using the same argument with $i$ in place of $iq$ and $k=am$ shows $\operatorname{reg}_H\mathcal G_m\leq am$.
Furthermore, the same vanishing argument applied to $M_m+kf^*H$ shows that
\begin{equation}\label{eq:singular-h1} H^1(X,\mathcal G_m(kH))=0\qquad(k\geq am). \end{equation}

Twist \eqref{eq:singular-sequence} by $kH$, with $k\geq am$.
By \eqref{eq:singular-h1}, every global section of $\mathcal Q_m(kH)$ lifts to a section of $\OO_X(mD+kH)$.
Since $\mathcal G_m(kH)$ is globally generated, the middle sheaf is globally generated precisely when $\mathcal Q_m(kH)$ is.
This proves \eqref{eq:singular-equivalence}.

It remains to bound the scheme-theoretic support of the quotients.
Put $G=K_Y+C-vf^*H$, so that $\mathcal G_m=f_*\OO_Y(G+mB)$. The divisor $G$ is $f$-exceptional.
Choose an effective Cartier divisor $\Gamma$ on $X$ such that $\Gamma-D$ is effective as a Weil divisor. If $s$ is a local section of $\OO_X(mD)$, then
\begin{equation}\label{eq:singular-pullback-effectivity} \operatorname{div}_Y(s)+mf^*\Gamma\geq0, \end{equation}
because $\operatorname{div}_X(s)+m\Gamma$ is an effective Cartier divisor.

Let $E$ run through the finitely many $f$-exceptional prime divisors.
The centers of $E$ lie in $\Sigma$, so that $e_E=\operatorname{ord}_E(\mathcal I_\Sigma)>0$.
Choose a positive integer $b$ large enough so that
\begin{equation}\label{eq:singular-b} b e_E+\operatorname{coeff}_E(B-f^*\Gamma) \geq\max\{0,-\operatorname{coeff}_E(G)\} \end{equation}
for every such $E$.
For any local $h\in\mathcal I_\Sigma^{bm}$, \eqref{eq:singular-pullback-effectivity} and \eqref{eq:singular-b} imply
\[ \operatorname{ord}_E(hs)+m\operatorname{coeff}_E(B)  +\operatorname{coeff}_E(G)\geq0. \]
\enlargethispage{2\baselineskip}
The same inequality also holds for all nonexceptional prime divisors, since $G$ has no nonexceptional components and the pushforward of
$B$ is $D$. 
Hence $hs$ is a local section of $\mathcal G_m=f_*\OO_Y(G+mB)$, and therefore \(\mathcal I_\Sigma^{bm}\OO_X(mD)\subseteq\mathcal G_m.\)
Passing to the quotient gives $\mathcal I_\Sigma^{bm}\mathcal Q_m=0$, as required.
\end{proof}

\section{Accumulation of jumping numbers}\label{sec:jumping}

The second construction uses a double cover $W$ of the same surface $S=E\times E$. 
\subsection{The double cover construction}

We keep the notation of Section~\ref{sec:construction}, and set
\begin{equation}\label{eq:N}  \NN=\PP\otimes\LL_1\otimes\LL_2   =\OO_S(\Delta+2F_1+2F_2).\end{equation}
The line bundle $\NN$ is ample as $2F_1+2F_2$ is ample and $\Delta$ is nef.
Moreover, $\NN^{\otimes2}$ is globally generated since, for the difference map $\delta:S\to E$, one has
\[  \NN^{\otimes2}  =\delta^*\OO_E(2o)\otimes p_1^*\OO_E(4o)  \otimes p_2^*\OO_E(4o), \]
and each factor is globally generated. 
Choose a smooth general member $B\in|\NN^{\otimes2}|$, and form the double cover
\(g:W\longrightarrow S \)
associated to $\NN$ and the section defining $B$.  
Since $B$ is smooth, then $W$ is also smooth. Since $H^0(S,\NN^{-1})=0$, then $H^0(W,\OO_W)=\CC$, and so $W$ is connected.

Let $R_W$ be the ramification divisor, then
\begin{equation}\label{eq:cover} g_*\OO_W=\OO_S\oplus\NN^{-1},\qquad \OO_W(R_W)\simeq g^*\NN,\qquad K_W=R_W.\end{equation}
For the last equality we choose the canonical divisor given by the pullback of a nowhere-vanishing two-form on the abelian surface $S$.
We let $\MM_i=g^*\LL_i$ and consider
\begin{equation}\label{eq:total-space}  q:Y=\Tot_W(\MM_1^{-1}\oplus\MM_2^{-1})   =\operatorname{Spec}_W\operatorname{Sym}(\MM_1\oplus\MM_2)   \longrightarrow W.\end{equation}
Let $G_i$ be the divisor given by the vanishing of the $i$-th fiber coordinate.
Then $G_1$ and $G_2$ are smooth, meet transversely along the zero section $W\subset Y$, and satisfy
\begin{equation}\label{eq:zero-divisors}  \OO_Y(G_i)\simeq q^*\MM_i^{-1},\qquad  \OO_Y(G_i)|_W\simeq\MM_i^{-1}. \end{equation}
These signs reflect the fact that the total space is defined via the negative line bundles $\MM_i^{-1}$.
Let
\[  C_0=\Spec\bigoplus_{r\geq0}H^0(E,\LL^{\otimes r}) .\]
Since the plane cubic $E$ is projectively normal, its section ring is generated in degree one, and the blow-up of $C_0$ at the vertex is $\Tot_E(\LL^{-1})$. 
Taking the product of two copies of this blow-up, we obtain a projective birational morphism
\[ Y_0=\Tot_S(\LL_1^{-1}\oplus\LL_2^{-1}) \longrightarrow C_0\times C_0. \]
Since $\MM_i=g^*\LL_i$, we have $Y=Y_0\times_S W$, and so the natural morphism $Y\to Y_0$ is finite of degree two, as it is the base change of the double cover $g\colon W\to S$.
It follows that the induced morphism $Y\to C_0\times C_0$ is projective and generically finite of degree two. Consider its Stein factorization
\begin{equation}\label{eq:stein}  Y\xrightarrow{f}Z\xrightarrow{\pi}C_0\times C_0.\end{equation}
The morphism $\pi$ is finite of degree two, while $f$ is projective and birational. Since the base is affine, this gives
\begin{equation}\label{eq:bigraded-ring}  Z=\Spec T,\qquad
T=\Gamma(Y,\OO_Y)=\bigoplus_{r,s\geq 0}T_{r,s},
\qquad
T_{r,s}:=H^0(W,\MM_1^r\otimes\MM_2^s). \end{equation}
Since \(Y\to C_0\times C_0\) is proper, \(T\) is finite over the coordinate ring of \(C_0\times C_0\).
Furthermore, $\Gamma(Y,\OO_Y)$ is integrally closed, since $Y$ is normal. Thus $Z$ is a normal affine fourfold.

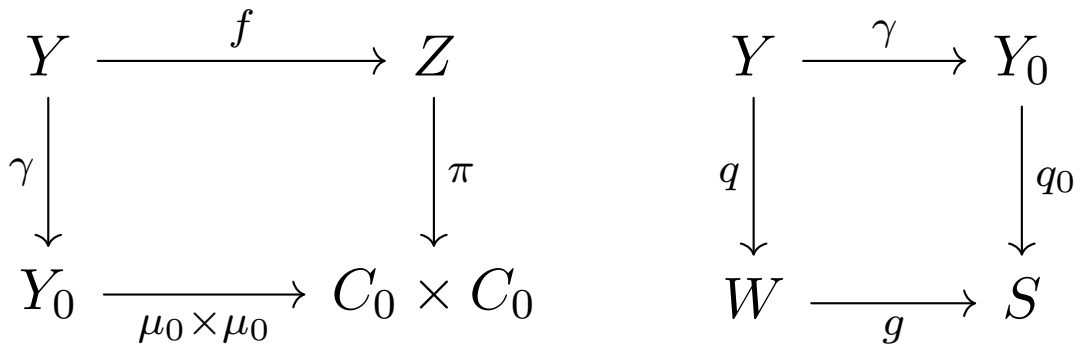
\begin{figure}[!htbp]
\centering
\begin{tikzcd}[column sep=3.5em,row sep=2.6em] Y \arrow[r,"f"] \arrow[d,"\gamma"']   & Z \arrow[d,"\pi"] \\
Y_0 \arrow[r,"\mu_0\times\mu_0"'] & C_0\times C_0 \end{tikzcd} \qquad
\begin{tikzcd}[column sep=2.7em,row sep=2.6em] Y \arrow[r,"\gamma"] \arrow[d,"q"']   & Y_0 \arrow[d,"q_0"] \\
W \arrow[r,"g"'] & S \end{tikzcd}
\caption{The right square is Cartesian; $\gamma$ is the induced finite double cover, and $q_0$ is the vector-bundle projection. In the left  square, $\mu_0$ is the affine vertex blow-up and $f$ is the birational part of the Stein factorization. 
 The divisors $G_1,G_2$ are contracted over \(\{v\}\times C_0\) and \(C_0\times\{v\}\), and their intersection $W$ is contracted to
 the point $x$.}
\label{fig:double-contraction}
\end{figure}

Over \((C_0\setminus\{v\})\times(C_0\setminus\{v\})\), the morphism \(Y\to C_0\times C_0\) is finite. 
 Hence $f$ is an isomorphism on the open subset  \(U=Y\setminus(G_1\cup G_2), \) which we identify with its image in $Z$. 
The complement $Z\setminus U$ is the inverse image under the finite morphism $\pi$ of $(\{v\}\times C_0)\cup(C_0\times\{v\})$, and hence has codimension two in $Z$. 
Thus the only exceptional divisors of $f$ are $G_1$ and $G_2$. The fiber of \(Y\to C_0\times C_0\) over \((v,v)\) is the zero section \(W\subset Y\). 
Since \(W\) is connected, it follows from the Stein factorization that \(\pi^{-1}(v,v)\) consists of a single closed point \(x\in Z\) and that \(f(W)=\{x\}\).
We write $R=q^*R_W$, and claim that the canonical divisors compatible with \eqref{eq:cover} are
\begin{equation}\label{eq:canonical}  K_Y=R-G_1-G_2,\qquad K_Z=f_*R. \end{equation}
To see this, let $\omega$ be the two-form on $W$ with divisor $R_W$, and let $z_1,z_2$ be local fiber coordinates. The rational four-form
\[ q^*\omega\wedge\frac{dz_1}{z_1}\wedge\frac{dz_2}{z_2} \]
has divisor $R-G_1-G_2$. Changes of trivialization add one-forms pulled back from $W$ to $dz_i/z_i$, and these additional terms vanish after wedging with $q^*\omega$. The expression therefore defines a global
rational form. Pushing forward the corresponding divisor gives $K_Z$.

We fix the ideal
\begin{equation}\label{eq:fixed-ideal} \fraka=\mathcal I_{\{v\}\times C_0}\cdot\OO_Z. \end{equation}
The vertex ideal becomes the ideal of the exceptional curve on the first blow-up, and so
\begin{equation}\label{eq:ideal}  \fraka\cdot\OO_Y=\OO_Y(-G_1).\end{equation}
Thus the exponent of $\fraka$ will affect the first cone direction only. 

\FloatBarrier
\subsection{Numerical constraints for anticanonical sections}

The following numerical calculation is the source of both estimates needed in the proof of Theorem \ref{thm:accumulation}. 

\begin{lemma}\label{lem:surface} Let $\ell>0$ be an integer. If \(H^0(S,\PP^{-\ell}\otimes\LL_1^a\otimes\LL_2^b)\ne0,\) for some  \(a,b\in\ZZ,\) then
\begin{equation}\label{eq:hyperbola} a,b> 0,\qquad 9ab\geq\ell^2.\end{equation}
Conversely, if $\alpha,\beta>0$ are rational numbers such that
$9\alpha\beta>1$ and $m\alpha,m\beta\in \ZZ$, then 
\begin{equation}\label{eq:amplebundle}  \PP^{-m}\otimes\LL_1^{m\alpha}\otimes\LL_2^{m\beta}\end{equation}
is ample, and in particular it is globally generated for every sufficiently large and divisible $m$.
\end{lemma}

\begin{proof}
Any effective divisor on an abelian surface is nef. 
For $Q=aL_1+bL_2-\ell P$, the identities \eqref{eq:intersections} give
\[ Q\cdot F_1=3b,\qquad Q\cdot F_2=3a,\qquad
 Q^2=2(9ab-\ell^2).\]
Nefness implies \eqref{eq:hyperbola}. Since $9ab\geq\ell^2>0$ and $a,b\geq0$, we have $a,b>0$.

For the converse implication, we put $Q=\alpha L_1+\beta L_2-P$ and $H=L_1+L_2$. Then
\[  Q^2=2(9\alpha\beta-1)>0,\qquad
 Q\cdot H=9(\alpha+\beta)>0. \]
Thus $Q$ lies in the component of the positive cone containing the ample class $H$. Every integral curve $\Gamma$ on the abelian surface is nef, so $\Gamma^2\geq0$ and $H\cdot\Gamma>0$. 
The Hodge index theorem now gives $Q\cdot\Gamma>0$. By the Nakai--Moishezon
criterion, $Q$ is ample. 
Clearing the denominators of $\alpha$ and $\beta$ gives an ample line bundle, and sufficiently high powers of this fixed line bundle are globally generated.
\end{proof}

We set
\[\KK_m=\OO_Z(-mK_Z),\qquad m\geq1, \]
viewed as a coherent fractional ideal using the canonical divisor \eqref{eq:canonical}. Since $Z\setminus U$ has codimension two and $\KK_m$ is reflexive, its global sections are its sections on $U$.
The map $q|_U:U\to W$ is a $\mathbb G_m^2$-bundle. We have \((q|_U)_*\OO_U  =\bigoplus_{r,s\in\ZZ}\MM_1^r\otimes\MM_2^s. \)
Moreover, $K_Y|_U=R|_U$, and applying the projection formula yields the decomposition
\begin{equation}\label{eq:laurent}  \Gamma(Z,\KK_m)=  \bigoplus_{r,s\in\ZZ}  H^0(W,\OO_W( -mR_W)\otimes\MM_1^r\otimes\MM_2^s). \end{equation}
Using \eqref{eq:cover}, the component of bidegree $(r,s)$ in \eqref{eq:laurent} is
\begin{equation}\label{eq:two-summands}
H^0(S,\PP^{-m}\otimes\LL_1^{r-m}\otimes\LL_2^{s-m})\oplus  H^0(S,\PP^{-(m+1)}\otimes\LL_1^{r-m-1}   \otimes\LL_2^{s-m-1}). \end{equation}
The second summand comes from the summand $\NN^{-1}$ of $g_*\OO_W$. Lemma~\ref{lem:surface} shows that every nonzero component has $r>m$ and $s>m$. 
In particular, these sections have no poles along $G_1$ or $G_2$.
We introduce the normalized parameters
\[  \alpha=\frac{r-m}{m},\qquad \beta=\frac{s-m}{m}\]
that lie in the closed region
\begin{equation}\label{eq:numerical-region}  \mathscr R=\{(\alpha,\beta):\alpha>0,\ \beta>0,  \ 9\alpha\beta\geq1\}.\end{equation}
The interior of this region corresponds to ample rational classes.

\subsection{Bounds for the anticanonical sheaves}

We now translate the numerical region into statements on $Y$. 

\begin{lemma}\label{lem:bounds}
The sheaves $\KK_m$ satisfy the following properties.
\begin{enumerate}
\item If $a,b$ are positive coprime integers and $\nu_{a,b}$ is the monomial divisorial valuation of weights $(a,b)$ at the generic point of $W=G_1\cap G_2$, then, for every $m\geq1$,
\begin{equation}\label{eq:lower}  \frac1m\nu_{a,b}(\KK_m) \geq a+b+\frac23\sqrt{ab}.\end{equation}
\item If $\alpha,\beta>0$ are rational and $9\alpha\beta>1$, then for every sufficiently large and divisible $m$ there is an inclusion
\begin{equation}\label{eq:upper}  \OO_Y\bigl(-mR-m(1+\alpha)G_1-m(1+\beta)G_2\bigr) \subseteq\KK_m\cdot\OO_Y.\end{equation}\end{enumerate}\end{lemma}

\begin{proof}
At the generic point of $W$, choose the fiber coordinates $z_1,z_2$ as parameters transverse to $W$. 
Since every nonzero element of $\CC(W)$ is a unit in $\OO_{Y,\eta_W}$, where $\eta_W$ is the generic point of $W$, the valuation $\nu_{a,b}$ is trivial on $\CC(W)^*$. 
We have
\[  \nu_{a,b}(z_1)=a,\qquad \nu_{a,b}(z_2)=b. \]
Since $a,b$ are coprime then $ \nu_{a,b}$ is given by the order of vanishing along a prime divisor on a toroidal modification of $Y$.
A homogeneous section $h$ of bidegree \((r,s)\) can be written as \(h=\sigma z_1^rz_2^s\), where \(\sigma\in\mathbb C(W)^*\). Since the valuation $\nu_{a,b}$ is trivial on $\CC(W)^*$,
we have $\nu_{a,b}(h)=ra+sb$.
Suppose first that $h$ is a nonzero section of
\(H^0(S,\PP^{-m}\otimes\LL_1^{r-m}\otimes\LL_2^{s-m}).\)
Setting $u=r-m$ and $w=s-m$, by Lemma~\ref{lem:surface} we have $u,w>0$ and $9uw\geq m^2$. Thus, by the arithmetic--geometric mean inequality,
\[\nu_{a,b}(h) =ra+sb=m(a+b)+ua+wb\geq m(a+b)+2\sqrt{abuw}\geq m\left(a+b+\frac23\sqrt{ab}\right). \]
If instead $h$ is a nonzero section of
\(H^0(S,\PP^{-(m+1)}\otimes\LL_1^{r-m-1} \otimes\LL_2^{s-m-1}), \) then
the same argument, with $m+1$ in place of $m$, gives a stronger lower bound.

By the valuation inequality, the above lower bound holds for any nonzero sum of such sections, and hence for every nonzero global section of $\KK_m$.
Since $Z$ is affine, $\KK_m$ is globally generated, and therefore
\[ \nu_{a,b}(\KK_m) =\min_{0\neq h\in H^0(Z,\KK_m)}\nu_{a,b}(h) \geq m\left(a+b+\frac23\sqrt{ab}\right). \]
This proves \eqref{eq:lower}.

For the second assertion, choose $m$ sufficiently divisible so that
Lemma~\ref{lem:surface} gives global generation of
\[\mathcal A_m=\PP^{-m}\otimes\LL_1^{m\alpha}
  \otimes\LL_2^{m\beta}.\]
Its pullback to $W$ is globally generated and, by \eqref{eq:cover},
\[g^*\mathcal A_m\simeq\OO_W(-mR_W)\otimes\MM_1^{m(1+\alpha)}\otimes\MM_2^{m(1+\beta)}.\]
We write $r=m(1+\alpha)$ and $s=m(1+\beta)$. 
Since $\mathcal B_m:=\OO_W(-mR_W)\otimes \MM_1^r\otimes\MM_2^s$ is globally generated, pulling back the evaluation morphism via $q$ gives a surjection
\[ H^0(W,\mathcal B_m)\otimes\OO_Y \twoheadrightarrow q^*\mathcal B_m \simeq\OO_Y(-mR-rG_1-sG_2).\]
Under the natural inclusion of the latter sheaf in \(\mathcal O_Y\), these sections correspond to homogeneous functions of bidegree \((r,s)\) in \eqref{eq:laurent}. Hence
\(\mathcal O_Y(-mR-rG_1-sG_2) \subseteq\KK_m\cdot\mathcal O_Y, \) which proves \eqref{eq:upper}. 
\end{proof}

The lower bound in \eqref{eq:lower} is obtained by minimizing the linear function $a\alpha+b\beta$ over the numerical region $\mathscr R$. More precisely, we have
\begin{equation}\label{eq:support} \inf_{(\alpha,\beta)\in\mathscr R}(a\alpha+b\beta) =\frac23\sqrt{ab}. \end{equation}
Its tangency point is
\((\alpha,\beta)=\left(\frac13\sqrt{\frac ba},   \frac13\sqrt{\frac ab}\right),\)
and this identity explains the weights used below. 

\subsection{Limiting multiplier ideals and the jumping sequence}

We recall the definition of de Fernex--Hacon \cite[Section~4]{dFH09}. For a fixed integer $m\geq1$, choose a log resolution $p:V\to Z$ resolving both $\fraka$ and $\KK_m$, and write
\[  \fraka\cdot\OO_V=\OO_V(-F),\qquad  \KK_m\cdot\OO_V=\OO_V(-D_m). \]
On this model, $D_m=p^\natural(mK_Z)$. With compatible canonical divisors, the $m$-limiting multiplier ideal is
\begin{equation}\label{eq:definition}  \JJ_m(Z,\fraka^t)  =p_*\OO_V\left(\left\lceil K_V-\frac1mD_m-tF\right\rceil\right),  \qquad t\geq0. \end{equation}
This ideal is independent of the chosen resolution. Moreover, $\JJ_m(Z,\fraka^t)\subseteq\JJ_{km}(Z,\fraka^t)$ for every $k\geq1$, and so the family has a unique largest member, denoted by $\JJ(Z,\fraka^t)$ \cite[Proposition~4.7 and Definition~4.8]{dFH09}.
For each fixed $t$, this largest member is attained for sufficiently divisible $m$ (note that $m$ depends on $t$).

Note that $\JJ(Z,\fraka^s)_x\subset\JJ(Z,\fraka^t)_x$ for any $s\geq t$ and we say that  positive real number $c$ is a jumping number at $x$ if
\[  \JJ(Z,\fraka^c)_x\subsetneq\JJ(Z,\fraka^t)_x  \qquad\text{for every }0\leq t<c. \]
For $n\geq1$, choose a nonzero section
\begin{equation}\label{eq:witness-section}  s_n\in H^0(S,\LL_1^2\otimes\LL_2^{n+1})\subset T_{2,n+1}. \end{equation}
Note that $H^0(S,\LL_1^2\otimes\LL_2^{n+1})\ne 0$, since each $\LL_i$ has positive degree on $E$. 
Via the above inclusion, we view $s_n$ as a homogeneous regular function on $Z$ of bidegree $(2,n+1)$. By construction,
\begin{equation}\label{eq:witness} \divisor_Y(s_n)\geq2G_1+(n+1)G_2. \end{equation}

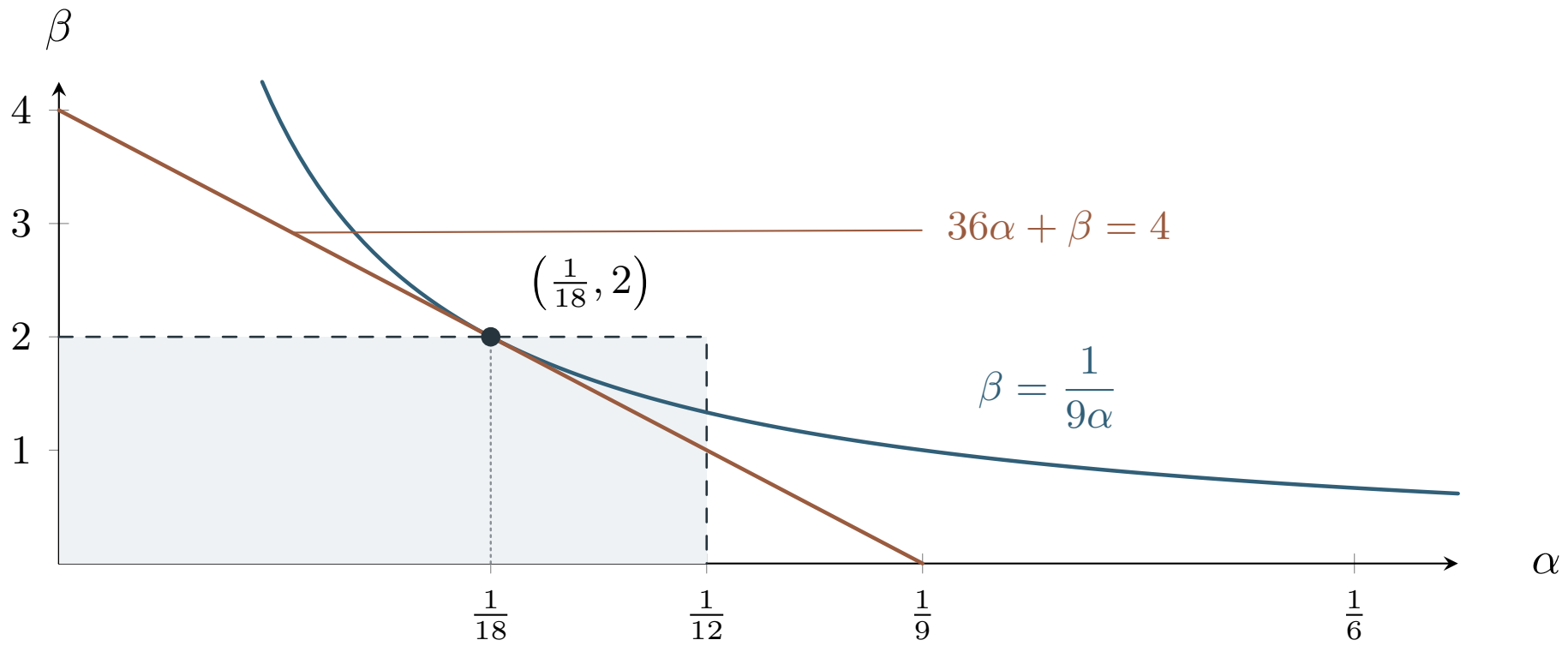
\begin{figure}[!htbp]
\centering
\begin{tikzpicture}
\begin{axis}[  width=.75\linewidth,height=5.3cm,
 axis lines=left,xmin=0,xmax=.18,ymin=0,ymax=4.25,
 xlabel={$\alpha$},ylabel style={rotate=-90}, ylabel={$\beta$},
 xlabel style={at={(axis description cs:1.04,0)},anchor=west},
 ylabel style={at={(axis description cs:0,1.03)},anchor=south},
 xtick={0.05555556,0.08333333,0.11111111,0.16666667},
 xticklabels={$\frac1{18}$,$\frac1{12}$,$\frac1{9}$,$\frac1{6}$},
 ytick={1,2,3,4},tick label style={font=\footnotesize},
 label style={font=\small},clip=false,
 every axis plot/.append style={line width=.85pt},
]
\path[fill=pale] (axis cs:0,0) rectangle (axis cs:.08333333,2);
\draw[ink,dashed,line width=.5pt]
 (axis cs:0,2)--(axis cs:.08333333,2)--(axis cs:.08333333,0);
\addplot[mapblue,domain=.026144:.18,samples=130] {1/(9*x)};
\addplot[exception,domain=0:.11111111] {4-36*x};
\addplot[only marks,mark=*,mark size=1.7pt,ink]
 coordinates {(.05555556,2)};

\draw[ink!55,densely dotted,line width=.45pt]
 (axis cs:.05555556,0)--(axis cs:.05555556,2);
\node[font=\footnotesize,anchor=south west] at (axis cs:.058,2.08)
 {$\left(\frac1{18},2\right)$};
\node[font=\footnotesize,text=mapblue,anchor=west]
 at (axis cs:.116,1.55) {$\beta=\dfrac1{9\alpha}$};
\node[font=\footnotesize,text=exception,anchor=west,align=left]
 at (axis cs:.112,2.95) {$36\alpha+\beta=4$};
\draw[exception,line width=.4pt] (axis cs:.111,2.94)--(axis cs:.030,2.92);
\end{axis}
\end{tikzpicture}
\caption{The case $n=2$. The shaded rectangle corresponds to
 $0<\alpha<1-t$, $0<\beta<2$, with $t=11/12<t_2=17/18$.
 The portion of the rectangle above the hyperbola corresponds to the ample classes used to show membership. At $t=t_2$ we have $\alpha=1/18$, and  the open rectangle no longer intersects $9\alpha\beta>1$.
 The normal vector $(36,1)$ gives the valuation proving  nonmembership at $t_2$.}
\label{fig:hyperbola}
\end{figure}

To deduce from \eqref{eq:upper} that $(s_n)_x\in\mathcal J(Z,\mathfrak a^t)_x$, it suffices to find rational numbers $\alpha,\beta$ satisfying
\begin{equation}\label{eq:choice}  0<\alpha<1-t,\qquad 0<\beta<n,\qquad 9\alpha\beta>1. \end{equation}
Such rational numbers exist exactly when $n(1-t)>1/9$. Equivalently, such rational numbers $\alpha,\beta$ exist if and only if $t<t_n$, where
\begin{equation}\label{eq:jump-sequence}  t_n=1-\frac1{9n}. \end{equation}
For $t=t_n$, the upper-right corner of the rectangle defined by \eqref{eq:choice} lies on the hyperbola $9\alpha\beta=1$ at the point
\((\alpha_n,\beta_n)=\left(\frac{1}{9n},n\right). \)
At this point the tangent line has equation
\begin{equation}\label{eq:tangent} 9n^2\alpha+\beta=2n. \end{equation}
Its primitive integral normal vector is $(9n^2,1)$. 
Figure~\ref{fig:hyperbola} illustrates the geometric interpretation of the inequalities in \eqref{eq:choice} and the choice of the weights $(9n^2,1)$ defining $\nu_n$.

\FloatBarrier
\subsection{Membership and nonmembership}

We prove that the functions \eqref{eq:witness-section} satisfy
\begin{equation}\label{eq:claim}
 (s_n)_x\in\JJ(Z,\fraka^t)_x \qquad {\rm for \ every }\ 0\leq t<t_n,\qquad  (s_n)_x\notin\JJ(Z,\fraka^{t_n})_x.
\end{equation}
The variety $Z$, the ideal $\mathfrak a$ and the point $x$ are independent of $n$, whereas the function $s_n$ and the divisorial valuation $\nu_n$ used to establish nonmembership depend on $n$.

\subsubsection*{Membership below the threshold}
Fix $0\leq t<t_n$ and choose rational numbers $\alpha,\beta$ satisfying \eqref{eq:choice}. 
Choose $m$ so that \eqref{eq:upper} holds, and take a simultaneous log resolution $h:V\to Y$ of $\KK_m\cdot\OO_Y$ and the divisors $R,G_1,G_2$. Set $p=f\circ h$ and write
\[ \KK_m\cdot\OO_V=\OO_V(-D_m),\qquad F=h^*G_1. \]
The inclusion of sheaves in \eqref{eq:upper} gives the inequality
\[  D_m\leq m h^*\bigl(R+(1+\alpha)G_1+(1+\beta)G_2\bigr). \]
Since $K_V=K_{V/Y}+h^*(R-G_1-G_2)$, subtracting a multiple of the divisors above yields
\begin{equation}\label{eq:compare}  K_V-\frac1mD_m-t h^*G_1  \geq K_{V/Y}-h^*\bigl((2+\alpha+t)G_1+(2+\beta)G_2\bigr).
\end{equation}

Let $\Theta=(2+\alpha+t)G_1+(2+\beta)G_2$, then the support of $\Theta$ has simple normal crossings on the smooth variety $Y$. We can then compute the multiplier ideals via
\[  h_*\OO_V\bigl(\lceil K_{V/Y}-h^*\Theta\rceil\bigr)  =\OO_Y\bigl(-\lfloor\Theta\rfloor\bigr). \]
Rounding up \eqref{eq:compare} and pushing forward gives
\begin{equation}\label{eq:J-inclusion}  \JJ_m(Z,\fraka^t)\supseteq f_*\OO_Y\bigl(-\lfloor2+\alpha+t\rfloor G_1   -\lfloor2+\beta\rfloor G_2\bigr). \end{equation}
By \eqref{eq:choice}, we have
\(\lfloor 2+\alpha+t\rfloor\leq 2\) and \(\lfloor 2+\beta\rfloor\leq n+1. \)
It follows from \eqref{eq:witness} that $s_n$ is a global section of the sheaf on the right-hand side of \eqref{eq:J-inclusion}. 
Hence $s_n\in H^0(Z,\mathcal J_m(Z,\mathfrak a^t))$. It follows that
\[ s_n\in\Gamma(Z,\JJ_m(Z,\fraka^t))     \subseteq\Gamma(Z,\JJ(Z,\fraka^t)). \]
This proves the first assertion of \eqref{eq:claim}.

\subsubsection*{Nonmembership at the threshold}
Let \(\nu_n=\nu_{9n^2,1} \) be the divisorial valuation with the weights determined by \eqref{eq:tangent}. 
Its center on $Y$ is $W$, hence its center on $Z$ is $x$. It is trivial on $\CC(W)^*$, so
\begin{equation}\label{eq:nu-witness}  \nu_n(s_n)=18n^2+n+1,\qquad  \nu_n(\fraka)=9n^2,\qquad \nu_n(R)=0. \end{equation}
The first equality holds for every nonzero choice in \eqref{eq:witness-section} since its coefficient is nonzero at the generic point of $W$ and its bidegree is $(2,n+1)$.

For any $m\geq1$, take a log resolution $p:V\to Z$ factoring through $Y$, resolving $\KK_m$ and $\fraka$, and containing the prime divisor
$E_n$ with $\operatorname{ord}_{E_n}=\nu_n$. The log discrepancy over
the smooth variety $Y$ is $9n^2+1$, and so
\(\operatorname{ord}_{E_n}(K_{V/Y})=9n^2.\)
Using \eqref{eq:canonical} and \eqref{eq:nu-witness}, we obtain
\[\operatorname{ord}_{E_n}(K_V)=9n^2+\nu_n(R-G_1-G_2)=-1.\]
Consequently, the $m$-limiting log discrepancy is
\begin{equation}\label{eq:m-discrepancy}A_{m,Z}(\nu_n):=1+\operatorname{ord}_{E_n}(K_V)       -\frac1m\nu_n(\KK_m)=-\frac1m\nu_n(\KK_m) \leq-(9n^2+1)-2n,\end{equation}
where the last inequality is \eqref{eq:lower}. It holds for every $m$,
without any divisibility requirement.

Membership of a germ $s$ in $\JJ_m(Z,\fraka^{t_n})_x$ requires
\[\nu_n(s)+A_{m,Z}(\nu_n)-t_n\nu_n(\fraka)>0. \]
Indeed, this follows by considering the coefficient of $E_n$ in \eqref{eq:definition} and observing that, for any integer $j$ and real number $c$, we have \(j+\lceil c\rceil=\lceil j+c\rceil\geq 0\) iff \(j+c>-1.\)
For $s_n$,  \eqref{eq:nu-witness} and
\eqref{eq:m-discrepancy} give
\[ \nu_n(s_n)+A_{m,Z}(\nu_n)-t_n\nu_n(\fraka)  \leq (1-t_n)9n^2-n=0.\]
Thus $(s_n)_x\notin\JJ_m(Z,\fraka^{t_n})_x$ for every $m\geq1$.
 Since $\JJ(Z,\fraka^{t_n})$ is the largest member of this family, we conclude that
\[(s_n)_x\notin\JJ(Z,\fraka^{t_n})_x. \]
This proves \eqref{eq:claim} and so every $t_n$ is a jumping number at the same point $x$. This sequence is strictly increasing and converges to $1$.

\subsection{Compactification}
To obtain the projective assertion of Theorem~\ref{thm:accumulation}, let $C$ and $\widetilde C$ be the projective cone and the corresponding vertex blow-up given in Section~\ref{sec:construction}. 
The product of the two rulings makes $\widetilde C\times\widetilde C$ a smooth projective $(\mathbb P^1\times\mathbb P^1$)-bundle over $S$, and therefore \(\overline Y=(\widetilde C\times\widetilde C)\times_S W \) is smooth and projective. 
Consider the Stein factorization
\[  \overline Y\xrightarrow{\overline f}\overline Z  \xrightarrow{\overline\pi}C\times C, \]
then $\overline Z$ is normal and four-dimensional, and it is projective because $\overline\pi$ is finite over the projective variety $C\times C$. 
Restriction to the open vertex chart $C_0\times C_0$ recovers \eqref{eq:stein}, and in particular, $Z$ is an open subset of $\overline Z$ containing $x$.
If we define \(\overline\fraka=\mathcal I_{\{v\}\times C}\cdot\OO_{\overline Z},\)
then the restriction of $\overline\fraka$ to $Z$ is $\fraka$, and we have
\[  \JJ(\overline Z,\overline\fraka^t)|_Z  =\JJ(Z,\fraka^t). \]
Therefore \eqref{eq:claim} implies  Theorem~\ref{thm:accumulation}.

\begin{remark}
The singularities are not isolated. On a general elliptic fiber of either projection of $S$, the bundle $\NN$ has degree three. The branch divisor therefore meets that fiber in six points, and its preimage in $W$ is a smooth double cover of $E$ of genus four, by Riemann--Hurwitz. 
Such curves are the exceptional fibers over general points of the two cone axes. Their transverse surface contractions are singular: the exceptional curves over a smooth point of a surface are rational, whereas these curves have genus four. 
Thus the axes give a two-dimensional locus of singularities on $Z$.
\end{remark}

\begin{remark}\label{rem:not-numerically-qg}
The variety $Z$ is not numerically $\QQ$-Gorenstein at $x$.
Numerical $\QQ$-Cartierness may be tested on the fixed resolution $f$ by \cite[Proposition~5.3]{BdFFU15}. Since $G_1,G_2$ are the only exceptional divisors, every $\QQ$-divisor on $Y$ pushing forward to $K_Z$ has the form
\(R+c_1G_1+c_2G_2.\)
Its restriction to the contracted surface $W$ has numerical class
\(g^*\bigl(P+(1-c_1)L_1+(1-c_2)L_2\bigr),\)
by \eqref{eq:cover} and \eqref{eq:zero-divisors}. This class cannot be numerically trivial. Pullback by a finite surjective morphism is injective on numerical divisor classes, and $P$ is not in the span of $L_1,L_2$. 
Hence no such divisor is numerically trivial on all curves contracted by $f$.
The fixed-resolution formula for numerically $\QQ$-Gorenstein varieties in \cite[Theorem~1.3]{BdFFU15} therefore does not apply.
\end{remark}

\medskip
\noindent\textbf{AI statement.}
We used ChatGPT to assist in the creation of the example in Theorem~\ref{thm:accumulation}, to polish the presentation and check the correctness of this note.

\end{document}